\documentclass[12pt]{amsart}
\usepackage{amsmath,amssymb,amsbsy,amsfonts,latexsym,amsopn,amstext,cite,
                                               amsxtra,euscript,amscd,bm,mathabx,mathrsfs, abraces}
\usepackage{url}
\usepackage[colorlinks,linkcolor=blue,anchorcolor=blue,citecolor=blue,backref=page]{hyperref}
\usepackage{color}
\usepackage{graphics,epsfig}
\usepackage{graphicx}
\usepackage{float} 
\usepackage[english]{babel}
\usepackage{mathtools}
\usepackage{todonotes}
\usepackage{url}
\usepackage[colorlinks,linkcolor=blue,anchorcolor=blue,citecolor=blue,backref=page]{hyperref}

\usepackage[norefs,nocites]{refcheck}

\hypersetup{breaklinks=true}

\usepackage[norefs,nocites]{refcheck}
\usepackage[english]{babel}
\begin{document}

\newtheorem{thm}{Theorem}
\newtheorem{lem}[thm]{Lemma}
\newtheorem{claim}[thm]{Claim}
\newtheorem{cor}[thm]{Corollary}
\newtheorem{prop}[thm]{Proposition} 
\newtheorem{definition}[thm]{Definition}
\newtheorem{question}[thm]{Open Question}
\newtheorem{conj}[thm]{Conjecture}
\newtheorem{rem}[thm]{Remark}
\newtheorem{prob}{Problem}

\def\ccr#1{\textcolor{red}{#1}}
\def\cco#1{\textcolor{orange}{#1}}

\newtheorem{ass}[thm]{Assumption}

\newtheorem{lemma}[thm]{Lemma}

\newcommand{\GL}{\operatorname{GL}}
\newcommand{\SL}{\operatorname{SL}}
\newcommand{\lcm}{\operatorname{lcm}}
\newcommand{\ord}{\operatorname{ord}}
\newcommand{\Tr}{\operatorname{Tr}}
\newcommand{\Span}{\operatorname{Span}}

\numberwithin{equation}{section}
\numberwithin{thm}{section}
\numberwithin{table}{section}

\def\vol {{\mathrm{vol\,}}}
\def\squareforqed{\hbox{\rlap{$\sqcap$}$\sqcup$}}
\def\qed{\ifmmode\squareforqed\else{\unskip\nobreak\hfil
\penalty50\hskip1em\null\nobreak\hfil\squareforqed
\parfillskip=0pt\finalhyphendemerits=0\endgraf}\fi}

\def \balpha{\bm{\alpha}}
\def \bbeta{\bm{\beta}}
\def \bgamma{\bm{\gamma}}
\def \blambda{\bm{\lambda}}
\def \bchi{\bm{\chi}}
\def \bphi{\bm{\varphi}}
\def \bpsi{\bm{\psi}}
\def \bomega{\bm{\omega}}
\def \btheta{\bm{\vartheta}}
\def \bmu{\bm{\mu}}
\def \bnu{\bm{\nu}}

\newcommand{\bfxi}{{\boldsymbol{\xi}}}
\newcommand{\bfrho}{{\boldsymbol{\rho}}}

\def\vX{\mathbf X}
\def\vY{\mathbf Y}

\def\cA{{\mathcal A}}
\def\cB{{\mathcal B}}
\def\cC{{\mathcal C}}
\def\cD{{\mathcal D}}
\def\cE{{\mathcal E}}
\def\cF{{\mathcal F}}
\def\cG{{\mathcal G}}
\def\cH{{\mathcal H}}
\def\cI{{\mathcal I}}
\def\cJ{{\mathcal J}}
\def\cK{{\mathcal K}}
\def\cL{{\mathcal L}}
\def\cM{{\mathcal M}}
\def\cN{{\mathcal N}}
\def\cO{{\mathcal O}}
\def\cP{{\mathcal P}}
\def\cQ{{\mathcal Q}}
\def\cR{{\mathcal R}}
\def\cS{{\mathcal S}}
\def\cT{{\mathcal T}}
\def\cU{{\mathcal U}}
\def\cV{{\mathcal V}}
\def\cW{{\mathcal W}}
\def\cX{{\mathcal X}}
\def\cY{{\mathcal Y}}
\def\cZ{{\mathcal Z}}
\def\Ker{{\mathrm{Ker}}}
\def\diag{{\mathrm{diag}}}

\def\sA{{\mathscr A}}

\def\NmQR{N(m;Q,R)}
\def\VmQR{\cV(m;Q,R)}

\def\Xm{\cX_m}

\def \A {{\mathbb A}}
\def \B {{\mathbb A}}
\def \C {{\mathbb C}}
\def \F {{\mathbb F}}
\def \G {{\mathbb G}}
\def \L {{\mathbb L}}
\def \K {{\mathbb K}}
\def \N {{\mathbb N}}
\def \Q {{\mathbb Q}}
\def \R {{\mathbb R}}
\def \Z {{\mathbb Z}}

\def \fA{\mathfrak A}
\def \fC{\mathfrak C}

\def \fF{\mathfrak F}
\def \fG{\mathfrak G}
\def \fH{\mathfrak H}
\def \fI{\mathfrak I}
\def \fJ{\mathfrak J}
\def \fL{\mathfrak L}
\def \fM{\mathfrak M}
\def \fP{\mathfrak P}
\def \fR{\mathfrak R}
\def \fS{\mathfrak S}
\def \fZ{\mathfrak Z}

\def \fUg{{\mathfrak U}_{\mathrm{good}}}
\def \fUm{{\mathfrak U}_{\mathrm{med}}}
\def \fV{{\mathfrak V}}
\def \fG{\mathfrak G}
\def \f{\mathfrak G}

\def\e{{\mathbf{\,e}}}
\def\ep{{\mathbf{\,e}}_p}
\def\eq{{\mathbf{\,e}}_q}

 \def\\{\cr}
\def\({\left(}
\def\){\right)}
\def\fl#1{\left\lfloor#1\right\rfloor}
\def\rf#1{\left\lceil#1\right\rceil}

\newcommand{\abs}[1]{\left| #1 \right|}

\def\Im{{\mathrm{Im}}}

\def \ovF {\overline F}

\newcommand{\pfrac}[2]{{\left(\frac{#1}{#2}\right)}}

\def \Prob{{\mathrm {}}}
\newcommand{\disc}{\operatorname{discr}}
\def\e{\mathbf{e}}
\def\ep{{\mathbf{\,e}}_p}
\def\epp{{\mathbf{\,e}}_{p^2}}

\def\Res{\mathrm{Res}}
\def\Orb{\mathrm{Orb}}

\def\vec#1{\mathbf{#1}}
\def \va{\vec{a}}
\def \vb{\vec{b}}
\def \vc{\vec{c}}
\def \vs{\vec{s}}
\def \vu{\vec{u}}
\def \vv{\vec{v}}
\def \vw{\vec{w}}
\def\vlam{\vec{\lambda}}
\def\flp#1{{\left\langle#1\right\rangle}_p}

\def\mand{\qquad\mbox{and}\qquad}

\title  
{Bounding the Additive Energy of Smooth Numbers}

\author[A. J. Harper]{Adam J Harper}
\address{Mathematics Institute, University of Warwick
Coventry, CV4 7AL, England, UK}
\email{a.harper@warwick.ac.uk}

\author[L. Matthiesen]{Lilian Matthiesen}
\address{Mathematisches Institut, 
Georg-August Universit{\"a}t,  G{\"o}ttingen, D-37073,  
Germany}
\email{lilian.matthiesen@mathematik.uni-goettingen.de}

\author[I. E. Shparlinski]{Igor E. Shparlinski}
\address{School of Mathematics and Statistics, 
University of New South Wales, Sydney NSW 2052, Australia}
\email{igor.shparlinski@unsw.edu.au}

\begin{abstract}
We seek upper bounds for the additive energy of the $y$-smooth numbers $n \leq x$, namely, the number of solutions of $n_1 + n_2 = n_3 + n_4$ with variables $n_i$ being $y$-smooth numbers up to $x$.

When $y \geq (\log x)^{K}$ or $y \leq c\log x$, for suitable constants $K$ and $c$, one can obtain an essentially optimal answer using existing methods. Our main contribution is a not quite optimal, but still fairly strong, bound of order $\Psi(x,y)^{3} \exp\(-\delta (\log x)/\log\log x\)$ (with a fixed $\delta > 0$)  on the missing range $c\log x \leq y \leq (\log x)^{K}$. This is proved via a Chebyshev-style argument that performs a sort of partial sieving on the smooth numbers.
 \end{abstract}

 \dedicatory{Dedicated to Roger Heath-Brown, in celebration of his 75th birthday}

\subjclass[2020]{11L07, 11N25}

\keywords{Smooth numbers, exponential sums, mean values, additive energy}

\maketitle


\section{Introduction}
\subsection{Set-up}
For $2 \le y \le x$ we define the set 
\[
\cS(x,y) := \{1 \le n \le x:~p\mid n, \, \text{prime} \ 
\Longrightarrow p \le y\}
\]
of {\em $y$-smooth numbers}, and consider the {\it additive energy\/}
\[
E(x,y) := \#\{(n_1,n_2,n_3, n_4)\in \cS(x,y)^4:~n_1+n_2 = n_3+n_4\}
\]
of this set. 

Our goal is to improve the trivial upper bound 
\begin{equation}
\label{eq:Triv}
E(x,y) \le    \Psi(x, y)^3
\end{equation}
where,  as usual, we denote
\[
\Psi(x,y) := \#  \cS(x,y). 
\]
Considering only the diagonal solutions where $\{n_1, n_2\} = \{n_3, n_4\}$, we see that always $E(x,y) \geq \Psi(x,y)^2$, say. Furthermore, we may write
\begin{equation}
\label{eq:MVT1} 
E(x,y) = \int_{0}^1 \left|S(\vartheta; x,y)\right|^4 \, d\vartheta
\end{equation}
where
\begin{equation}
\label{eq:MVT2} 
S(\vartheta; x,y) := \sum_{n \in \cS(x,y)} e^{2\pi i \vartheta n} ,
\end{equation}
and considering the contribution to the integral in~\eqref{eq:MVT1}  from $0 \leq \vartheta \leq 1/(10x)$, say (where $|S(\vartheta; x,y)| \gg \Psi(x,y)$) we also get a lower bound
\[
 E(x,y) \gg \frac{\Psi(x,y)^{4}}{x} . 
 \]
On a very wide range of $x$ and $y$ (perhaps for all $2 \leq y \leq x$), it seems reasonable to conjecture that these lower bounds reflect the true size of $E(x,y)$, in other words that we should also have
\[
E(x,y) \ll \frac{\Psi(x,y)^4}{x} + \Psi(x,y)^2 , 
\]
where, as usual $A\ll B$, $B \gg A$ are equivalent to $A = O(B)$. 

While the study of $E(x,y)$ is hopefully quite natural and of independent interest, some of our motivation stems 
from  the link between the additive energy and 
the Poissonian pair correlation  of the fractional parts, see~\cite[Theorem~1]{ALL}
and a much stronger result in~\cite[Theorem~5]{BlWa}. 
Furthermore, using~\cite[Theorem~1.1]{BMS} one can use a bound on the  
energy $E(x,y)$ to derive a large sieve inequality with smooth moduli.

\subsection{Previous results}\label{Hsecprevious}

A very special case of an exponential sums result of Harper~\cite[Theorem~2]{Harp} immediately implies that for some absolute constant $K_0 >0$  and $\(\log x\)^{K_0} \le y \le x$, and $x$ large, we have  the optimal bound 
\begin{equation}
\label{eq:HarpBound}
E(x,y)  \asymp  \frac{\Psi(x,y)^4}{x} .
\end{equation}
where we use $A\asymp B$ as an equivalent of $A\ll B \ll A$. 
With a little more work on the major arcs, this could be further refined to an asymptotic for $E(x,y)$. The constant $K_0$ could in principle be computed, but would likely be rather (although not absurdly) large.

Furthermore, for $\(\log x\)^{K} \le y \le \(\log x\)^{O(1)}$ with any fixed $K > 12$, an improvement of~\eqref{eq:Triv} with a 
power saving has been given in~\cite{MaShp}. 

Before continuing, it is perhaps worth emphasising the behaviour of the counting function $\Psi(x,y)$. This is discussed in detail in, for example,~\cite{Gran2,HilTen} (see also Section~\ref{Hsubsec:smoothcounting} below), but in particular by~\cite[Equation~(1.14)]{Gran2}, for any fixed $K>1$ we have
\begin{equation}
\label{eq:Growth Psi}
    \Psi(x, (\log x)^K)=x^{1-\kappa+o(1)}, \qquad  x\to\infty ,
\end{equation}  
where 
\[
\kappa := 1/K, 
\] 
see also~\eqref{eq:Phi-bound} below for a more precise estimate.

Thus, we infer from~\eqref{eq:Growth Psi} that  in our remaining regime, say $y \leq (\log x)^{12.1}$ (and indeed even for larger $y$), the set $\cS(x,y)$ is very sparse, and this is what makes the problem challenging.

By a very special case of Bourgain, Garaev, Konyagin and Shparlinski~\cite[Corollary~16]{BGKS} we have 
\begin{equation}
\label{eq: S-UnitEq}
E(x,y) \ll   \Psi(x,y)^2 +  \Psi(x,y)  \exp\(O\(\frac{y}{\log y}\)\) .
\end{equation}
Using a classical result of  de Bruijn~\cite[Theorem~1]{dBr} (which we present as 
Lemma~\ref{lem:de Bruijn} below), one can show that for some absolute constant $c_0 > 0$ and  $2 \le y \le c_0\log x$ the first term 
in~\eqref{eq: S-UnitEq} dominates. In particular, for such small $y$ we have $E(x,y) \asymp \Psi(x,y)^2$.

Thus, our task here is to investigate $E(x,y)$, trying to improve the easy upper bound $\Psi(x,y)^3$, when $c_0 \log x \leq y \leq (\log x)^{K_0}$ (or $c_0 \log x \leq y \leq (\log x)^{12.1}$). As previously mentioned, the bound~\eqref{eq:HarpBound} is proved by directly working with the exponential sums $S(\vartheta; x,y)$, as in~\eqref{eq:MVT1} and~\eqref{eq:MVT2}, using techniques from number theory and harmonic analysis. The bound~\eqref{eq: S-UnitEq} follows from a deep result in the theory of $\cS$-unit equations. Neither of these methods seems capable of covering the missing range of $y$ (apart from possible adjustments to the values of $c_0 , K_0$), so another approach is required.

\subsection{New bounds and discussion}

Here, using a Chebyshev-style argument, we get a weaker bound, which, however is nontrivial on the full range not covered by the exponential sum and $\cS$-unit methods discussed earlier. 

\begin{thm}
\label{thm:energy-2} 
Fix $c > 0$ and $K > 1$. There exists a constant $\delta > 0$, depending only on $c$ and $K$,  such that, uniformly for all large $x$ and $c\log x \leq y \leq (\log x)^{K}$, we have 
\[
E(x,y)     \ll   \Psi(x,y) ^{3}  \exp\{-\delta (\log x)/\log\log x \} .
\] 
\end{thm}

In view of the existing results discussed in Section~\ref{Hsecprevious}, the interesting case of Theorem~\ref{thm:energy-2} is when $c=c_0$ and $K = K_0$, but the proof of Theorem~\ref{thm:energy-2} runs in the same way for any $c > 0$ and $K > 1$. As the reader may verify by consulting the estimates for $\Psi(x,y)$ in Section~\ref{Hsubsec:smoothcounting}, the bound in Theorem~\ref{thm:energy-2} is not as good as the conjectured $\frac{\Psi(x,y)^4}{x} + \Psi(x,y)^2$, but it is nevertheless fairly strong. For example, when $y \asymp \log x$ the conjectured bound would become $\asymp \Psi(x,y)^2$, which in fact is roughly comparable to the bound from Theorem~\ref{thm:energy-2} except for the value of $\delta$. When $y = (\log x)^{K}$, one expects to be able to save a small power of $x$ (depending on $K$).

The proof of Theorem~\ref{thm:energy-2} is based on the simple idea that, roughly speaking, if a number $n \approx x$ is $y$-smooth then $\sum_{p\mid n, p \leq y} \log p \approx \log x$. Thus we can upper bound the indicator function of $n$ being $y$-smooth by an expression like $(\frac{1}{\log x} \sum_{p\mid n, p \leq y} \log p)^{\ell}$, where $\ell \in \N$ is an exponent at our disposal. And, roughly speaking, we can upper bound $E(x,y)$ by an expression like 
\[
 \sum_{n_1, n_2, n_3 \in \cS(x,y)} \Biggl(\frac{1}{\log x} \sum_{p\mid (n_1 + n_2 - n_3), p \leq y} \log p \Biggr)^{\ell} . 
 \]
Expanding the $\ell$-th power, the estimation of this expression reduces to counting triples of smooth numbers $n_1, n_2, n_3$ satisfying congruence conditions modulo products of primes 
up to $y$.

To obtain a strong upper bound, one needs to choose $\ell$ rather large here. There are also some subtleties that become important for $y$ as small as in Theorem~\ref{thm:energy-2}, and need to be handled carefully. For example, if $n_1, n_2, n_3$ have a large common divisor (which is 
necessarily  $y$-smooth) one does get a big contribution to the inner sum, so one needs to check that the number of such triples is small enough to be discarded. Furthermore, the relation 
$\sum_{p \mid n, p \leq y} \log p \approx \log x$ is not really valid, as one needs to allow for prime divisors of potentially high multiplicity. We show that, usually, we can still restrict to prime divisors of uniformly bounded multiplicity, which is helpful when organising the congruence conditions produced in the argument. 
As noted, Theorem~\ref{thm:energy-2} depends on upper bounds for smooth numbers in arithmetic progressions, the relevant range being where $y$ is small and the modulus of the progression, of size of order $y^{\ell}$, is very large. 
The bounds we input are actually fairly weak, but it turns out that only a relatively modest saving over a trivial bound (but valid with $\ell$ large) is enough to obtain the fairly strong conclusion in Theorem~\ref{thm:energy-2}.

We remark that a related idea, of upper bounding the number of smooth values (of a polynomial) essentially by the number of values having a smooth divisor on a carefully chosen range, appears in work of La Bret\`eche and Drappeau~\cite{dlBDra}.

\section{Smooth number preparations} 

\subsection{Counting}\label{Hsubsec:smoothcounting}
We first observe that many estimates in the theory of smooth numbers are given in 
terms of a certain function $\alpha(x,y)$, known as the {\it saddle point\/} corresponding to the $y$-smooth numbers
up to $x$ as discussed in~\cite{Harp, HilTen}. 
We do not need its exact definition here, but in particular $\alpha(x,y)$ satisfies 
\begin{equation}
\label{eq: alphaxy}
\alpha(x,y) = (1+o(1))\frac{\log(1+y/\log x)}{\log y}
\end{equation}
provided that $y \leq x$ and $y \to \infty$,  
see~\cite[Theorem~2]{HilTen}. Thus if $y = (\log x)^{K}$ for some fixed $K > 1$, then
\[
\alpha(x,y) = 1 - \kappa + o(1)
\]
where $\kappa = 1/K$.

By~\cite[Corollary~1]{HilTen}, if 
\[
y  \gg  \log x
\]
then we have the both-sided bound 
\begin{equation}
\label{eq:Phi-bound}
\Psi(x,y)   \asymp x^{\alpha}  \zeta(\alpha, y) u^{-1/2}  \(\log \(1+\frac{y}{\log x}\)\)^{-1} , 
 \end{equation} 
 where 
 \[
 \alpha := \alpha(x,y), \qquad u := \frac{\log x}{\log y} ,
\]
and
 \begin{equation}
\label{eq:zeta}
\zeta(\alpha,y) := \sum_{\substack{d=1, \\ d \; \text{is} \; y \; \text{smooth}}}^{\infty} \frac{1}{d^{\alpha}} = \prod_{p \leq y} \(1 - \frac{1}{p^{\alpha}}\)^{-1}
 \end{equation}
is the usual  Dirichlet series (or Euler product) corresponding to the $y$-smooth numbers.
 
We make frequent use of the following estimate on $\zeta(\sigma,y)$ (for various choices of $\sigma$), which is a somewhat simplified special case of  the asymptotic formula given by Montgomery 
 and  Vaughan~\cite[Equation~(7.25)]{MoVa}.
 
 \begin{lemma}
\label{lem: zeta-MV} Let $\sigma_0 < 1$ be a fixed real positive number. 
Then for a sufficiently large $y$ and $\sigma$ with 
\[
\frac{2}{\log y} \le \sigma  \le \sigma_0
\]
we have 
\[
\zeta(\sigma,y)  
  \le  \exp\( \gamma_0\frac{y^{1-\sigma}}{\log y}\), 
\]
where $\gamma_0$ depends only on $\sigma_0$. 
\end{lemma}

Finally, we recall the following result of 
de Bruijn~\cite[Theorem~1]{dBr}.

\begin{lemma} 
\label{lem:de Bruijn}
For $2<y\leq x$, we have
\[
\log \Psi(x,y)
= Z \(1+O\((\log y)^{-1} + (\log\log x)^{-1} +(u+1)^{-1}\) \) , 
\]
where 
\[
Z=\log\(1+\frac{y}{\log x}\) \cdot \frac{\log x}{\log y}+ \log\(1+\frac{\log x}{y}\)\cdot \frac{y}{\log y}
\]
and
\[
u=(\log x)/(\log y).
\]
\end{lemma}

\subsection{Structure of divisors of smooth numbers} 

As before, let $\alpha(x,y)$ be the {\it saddle point\/}. Throughout this section, we abbreviate $\alpha(x,y)$  simply  as $\alpha$.

With this convention, we  recall the uniform bound 
\begin{equation}
\label{eq:Phi-sublin}
 \Psi(x/z,y)  \ll z^{-\alpha} \Psi(x,y), \qquad  z \geq 1 , \  2 \leq y \leq x ,
 \end{equation} 
see the bound of La Bret\`{e}che and Tenenbaum~\cite[Th\'{e}or\`{e}me~2.4(i)]{dlBTen} (taken with $m=1$).

Also, for a prime $p$,  we use $\nu_p(n)$ to denote the $p$-adic valuation of an integer $n \ne 0$.

\begin{lem}
\label{lem:r-pow}
For any $c > 0$ and $\eta > 0$ there is some integer $k \ge 1$ such that, for $x$ large enough in terms of $c, \eta$ and for $c\log x \leq y  \le x$, the following is true: 
For all $n \in \cS(x,y)$, apart from at most $B = O(\Psi(x,y)/x^{\eta \alpha/16})$ exceptions, we have
\begin{equation}
\label{eq: sum-nu}
\sum_{p:~0 < \nu_p(n) \le  k } \nu_p(n)  \log p \geq  (1-\eta) \log x . 
\end{equation}
\end{lem}

\begin{proof}
Without loss of generality, we assume that $c$ is sufficiently small. Before embarking on the proof, note that on our range of $y$, the estimate~\eqref{eq: alphaxy} implies that 
\[
 \alpha \geq \frac{0.5 c}{ \log y} . 
 \]
As can be seen below, the proof goes most easily when $\alpha$ is larger, becoming more challenging as $\alpha$ gets smaller (corresponding, for given $x$, to $y$ getting smaller).

We have to upper bound the quantity of $n \in\cS(x,y)$ with $m(n) \le x^{1-\eta}$, 
 where
 \[
 m(n) := \prod_{p:~0 < \nu_p(n) \le  k} p^{\nu_p(n)} . 
 \]
 Any such $n$ must either be at most $x^{1-\eta/2}$, or must be divisible by $d^{k}$,  where 
\[
d  := \prod_{p:~ \nu_p(n)  > k} p^{\fl{\nu_p(n)/k}} 
\]
satisfies (since for $\xi \geq 1$ we have $\fl{\xi} \ge \xi/2$)
\begin{align*} 
d^{k}& = \prod_{p:~ \nu_p(n)  > k} p^{k \fl{\nu_p(n)/k}} \ge
 \prod_{p:~ \nu_p(n)  > k} p^{\nu_p(n)/2} \\
 & = \(n/m(n)\)^{1/2}  \ge \(n/x^{1-\eta}\)^{1/2} \ge x^{\eta/4} .
\end{align*}
This $d$ is necessarily also $y$-smooth. 
 
 So, the quantity $B$ of ``bad'' $n \in \cS(x,y)$, which fail the desired 
 inequality~\eqref{eq: sum-nu}, certainly satisfies
\[
B  \le \Psi(x^{1-\eta/2}, y) + \sum_{\substack{d \geq x^{\eta/(4k)} \\ d \in\cS(x,y)}} \Psi(x/d^{k},y) . 
\]
Using~\eqref{eq:Phi-sublin}, we see that  
\begin{equation}
\label{eq:Bound B}
B  \ll \frac{\Psi(x,y)}{x^{\alpha \eta/2}} +\Psi(x,y) \sum_{\substack{d  \geq  x^{\eta/(4k)} \\ d \in\cS(x,y)}} \frac{1}{d^{\alpha k}}. 
 \end{equation}

{\em The easiest case.} If it happens that $\alpha \ge 1/2$, then for any  
 \begin{equation}
\label{eq: k ge 4}
 k \ge 4
 \end{equation} 
we trivially derive
\begin{equation}
\label{eq:large alpha}
 \sum_{\substack{d  \geq  x^{\eta/(4k)} \\ d \in\cS(x,y)}} \frac{1}{d^{\alpha k}} \leq \sum_{d  \geq  x^{\eta/(4k)}} \frac{1}{d^{\alpha k}} \ll x^{-\eta(\alpha k - 1)/(4k)} \ll x^{-\alpha \eta/8} .
 \end{equation} 
Thus from~\eqref{eq:Bound B} and~\eqref{eq:large alpha}  we see that we can now assume that $\alpha < 1/2$.

 Without loss of generality we can assume that $k = 2r$ is even.
 
Recalling the definition~\eqref{eq:zeta} of the Dirichlet series corresponding to the $y$-smooth numbers, we now estimate
\begin{equation}
\label{eq:Bound Sum}
 \begin{split}
 \sum_{\substack{d  \geq x^{\eta/(8r)}\\ d \in\cS(x,y)}} \frac{1}{d^{2\alpha r}} & \le 
  \frac{1}{x^{\alpha \eta/ 8}}  \sum_{\substack{d  \geq x^{\eta/(8r)}  \\ d \in\cS(x,y)}} \frac{1}{d^{\alpha r}}  \\
  & \le 
    \frac{1}{x^{\alpha \eta/ 8}}  \sum_{d \in\cS(x,y)} \frac{1}{d^{\alpha r}} 
=  \frac{1}{x^{\alpha \eta/ 8}} \zeta(\alpha r,y) .
\end{split} 
 \end{equation}

{\em The intermediate case.} Let $C > 2$ be a sufficiently large constant, to be chosen shortly (depending on $\eta$). 
If 
\begin{equation}
\label{eq:small alpha}
\frac{1}{2} > \alpha   \geq    \frac{C}{ \log y}, 
 \end{equation} 
then for any $r \ge 1$, by Lemma~\ref{lem: zeta-MV} we get
\begin{equation}
\label{eq: zeta alpha}
\zeta(\alpha r,y)  \le \zeta(\alpha,y)  \le  \exp\( \gamma_0 \frac{y^{1-\alpha}}{\log y}\)
 \end{equation} 
 for some absolute constant $\gamma_0$.
 
Furthermore, combining~\cite[Lemma~1]{HilTen}
and~\cite[Equation~(3.5)]{HilTen} (noting that~\eqref{eq: alphaxy} and~\eqref{eq:small alpha} imply $e^{C-1}\log x \leq y \leq (\log x)^{2+o(1)}$, say) we have 
\[
(1-\alpha) \log y =  \log(u \log u)  + O(1), 
\]
where as usual 
\[
u = \frac{\log x}{\log y} .
\]
Hence
\[
 \frac{y^{1-\alpha}}{\log y} \ll   \frac{u \log u}{\log y} \ll u. 
\]
Substituting this bound in~\eqref{eq: zeta alpha}, we see that 
\[
\zeta(\alpha,y) \le \exp\(O(u)\)
\] 
(where the implied constant is absolute).
Since by~\eqref{eq:small alpha}, 
\[
u \le C^{-1} \alpha \log x,
\]
if $C$ is sufficiently large (depending on $\eta$) then we  have
\[
\zeta(\alpha,y) \le  x^{\alpha \eta/16}.
\] 
Recalling~\eqref{eq:Bound B} and~\eqref{eq:Bound Sum}, we conclude the proof in this case as well. 

{\em The hardest case.} Finally suppose
\begin{equation}
\label{eq: small alpha}
 \frac{0.5 c}{ \log y} \le  \alpha  <  \frac{C}{ \log y} . 
 \end{equation} 
We observe, for use in a moment, that the upper bound in~\eqref{eq: small alpha} together with~\eqref{eq: alphaxy}
imply that $y  \ll \log x$, where the implied constant depends only on $C$ and thus only on $\eta$. Therefore, using that for $0 < \xi \ll 1$ we have $\log(1 +\xi) \gg \xi$, again by~\eqref{eq: alphaxy} we get
\[
\alpha \gg  \frac{1}{\log y} \cdot \frac{y}{\log x} ,
\]
where the implied constant depends only on $\eta$. 

We always take
  \begin{equation}
\label{eq: r > 4/c}
 r \ge 4/c
 \end{equation} 
(but ultimately bounded in terms of $c$ and $\eta$ only), so that
 \[
 \frac{Cr }{ \log y} \geq  \alpha r  
 \geq  \frac{2}{\log y}
\]
and hence Lemma~\ref{lem: zeta-MV} applies to $\zeta(\alpha r ,y)$. Therefore, we have 
\begin{equation}
\label{eq: bound zeta}
\zeta(\alpha r ,y) \le   \exp\( \gamma_0 \frac{y^{1-\alpha r}}{\log y}\).
 \end{equation} 

Since
\[
\alpha \gg  \frac{1}{\log y} \cdot \frac{y}{\log x} ,
\]
we get
\begin{equation}
\label{eq: bound 1}
 \frac{y^{1-\alpha r}}{\log y} \ll y^{-\alpha r} \alpha \log x
 \end{equation} 
 with the same comment that the implied constant depends only on $\eta$. 
Furthermore, the lower bound in~\eqref{eq: small alpha} crucially implies that 
\begin{equation}
\label{eq: bound 2}
y^{-\alpha r} =  \exp(-\alpha r \log y) \le   \exp\(-0.5 c r\).
 \end{equation} 
 
Inserting the bounds~\eqref{eq: bound 1} and~\eqref{eq: bound 2} in~\eqref{eq: bound zeta}
we obtain 
\[
\zeta(\alpha r ,y)  \le \exp\(C_0 \exp\(-0.5 c r\) \alpha \log x\), 
\]
for some  constant $C_0 >0$ depending only on $\eta$.

We now take $r$ sufficiently large (in terms of $c$ and $\eta$), in particular to satisfy~\eqref{eq: r > 4/c}, so that for $k=2r$ we have~\eqref{eq: k ge 4}
and also so that 
\[
C_0 \exp\(-0.5 c r\)  \le \frac{\eta}{16}. 
\]
Then in~\eqref{eq:Bound Sum} we get
\[
 \frac{1}{x^{\alpha \eta/ 8}} \zeta(\alpha r,y) \leq \frac{1}{x^{\alpha \eta/ 8}} x^{\alpha \eta/ 16} \leq \frac{1}{x^{\alpha \eta/ 16}} , 
 \]
completing the proof. 
\end{proof}

Informally,  Lemma~\ref{lem:r-pow} says that on the range $c\log x \leq y  \le x$, most of the size of a typical $y$-smooth number is still accounted for by its prime divisors of uniformly bounded multiplicity. Notice this is a somewhat delicate statement, and in particular~\eqref{eq: sum-nu} is certainly {\em not} true when $y = o(\log x)$, since on that range we see
\[
 \sum_{p:~0 < \nu_p(n) \le  k } \nu_p(n)  \log p \leq k \sum_{p \leq y} \log p \ll k y = o(\log x) 
 \]
for any fixed $k$.

\subsection{Smooth numbers in arithmetic progressions}
For $2 \leq y \leq x$ and natural numbers $a,q$, define
\[
 \Psi(x,y;q,a) := \#\{n \in \cS(x,y) :~n \equiv a \pmod q\} , 
 \]
and also set
\[ \Psi_{q}(x,y) := \#\{n \in \cS(x,y) :~\gcd(n,q) = 1\} . \]
We  require reasonable upper bounds for $\Psi(x,y;q,a)$ when $\gcd(a,q)=1$, and in this direction we have the following.

\begin{lem}\label{lem:smoothapbound}
Uniformly for all $2 \leq y \leq x$, all $q \leq x$ and all $a$ with  $\gcd(a,q) = 1$, we have
\[ \Psi(x,y;q,a) \ll \(y + (\log q)^{2}\) \frac{\Psi_{q}(x,y)}{\Psi_{q}(q,y)} . \]
Furthermore, if $y$ is large and $q$ has at most $0.49y/\log y$ prime factors that are at most $y$, then
\[ \Psi(x,y;q,a) \ll y \(y + (\log q)^{2}\) (2\log q)^{(\log q)/\log y} \frac{\Psi(x,y)}{q} . \]
\end{lem}

\begin{proof}
For the first part, the result of Granville~\cite[Theorem~4]{Gran1} implies that
\[
\Psi(x,y;q,a)
\ll \frac{\Psi_q(x,y)}{q}
\max_{q \leq z \leq q \max\{y, \(\log q\)^2\}}
\left\{ \frac{z}{\Psi_q(z,y)} \right\}.
\]
Upper bounding the numerator $z$ by $q\(y + (\log q)^{2}\)$, and lower bounding the denominator $\Psi_q(z,y)$ by $\Psi_q(q,y)$, yields the claimed estimate.

For the second part, if $q \leq y$ then the claimed bound is trivial, so suppose that $q > y$ has $r \leq 0.49y/\log y$ prime factors that are at most $y$. A simple and slightly crude combinatorial argument shows that
 \[
  \Psi_{q}(q,y) \ge  
\frac{1}{k!} \(\pi(y)-r\)^k \geq \left(\frac{\pi(y)-r}{k} \right)^k ,
 \]
 where 
\[
 k = \fl{\frac{\log q}{\log y}} \geq 1 .
 \]
Note that $\pi(y) \geq 0.99y/\log y$, say, by the Prime Number Theorem. Thus we certainly have
\[ \Psi_{q}(q,y) \ge \(\frac{y}{2k\log y} \)^k \ge \(\frac{y}{2\log q} \)^k \ge \frac{q}{y} \(\frac{1}{2\log q} \)^k . 
\]
Applying this bound for the denominator from the first part, and simply noting that $\Psi_{q}(x,y) \leq \Psi(x,y)$, yields the result.
\end{proof}

On a wide range of the parameters $x,y,q$, it seems reasonable to expect that $\Psi(x,y;q,a)$ should be around $\Psi_{q}(x,y)/\varphi(q)$ for all $(a,q)=1$. Strong results of this type have been established when $q \leq y^{O(1)}$ (see, for example, works of Granville~\cite{Gran1}, Harper~\cite{Harp2} and Soundararajan~\cite{Sound}), but for our application here we wish to handle the case where $q$ is much larger compared with $y$ (and where $y$ is very small compared with $x$, which creates additional difficulties). The relatively ``low-tech'' bound in 
Lemma~\ref{lem:smoothapbound} (given some important input from the result of 
Granville~\cite[Theorem~4]{Gran1}) can still be non-trivial in this regime (provided $\log\log q$ 
remains a bit less than $\log y$, to keep the factor 
$(2\log q)^{(\log q)/\log y} = q^{\log(2\log q)/\log y}$ under control), and 
turns out to be adequate input for our arguments.

In this connection, we stress that the restriction to looking at {\em coprime} residue classes $a$ is important, especially when $y$ is small. For example, if $q$ is itself $y$-smooth then clearly $\Psi(x,y;q,q) = \Psi(x/q,y)$, and if $y \approx (\log x)^{K}$ with $K > 1$ fixed (say) this is approximately  $(x/q)^{1-1/K} \approx \Psi(x,y)/q^{1-1/K}$. This is potentially much larger than 
$\Psi_{q}(x,y)/\varphi(q)$, and also (depending on the relative sizes of $q$ and $y$) potentially much larger than the bound from Lemma~\ref{lem:smoothapbound}.

 \section{Proof of Theorem~\ref{thm:energy-2}}
 
  \subsection{Preliminaries}
Recall we assume in this theorem that
  \begin{equation}
\label{eq: small y}
c \log x \le y \le (\log x)^{K} .
 \end{equation} 

Let $\eta > 0$ be a parameter, to be chosen later in terms of $c$. Let $k$ (depending 
only on $c$ and $\eta$) be as in Lemma~\ref{lem:r-pow}, but applied with $\eta$ replaced by $\eta/2$.
 First we note that the contribution  $F_{\eta}(x,y)$ to $E(x,y)$ from 
quadruples $\(n_1,n_2,n_3,n_4\)\in \cS(x,y)^4$ where all entries are in the exceptional set 
of Lemma~\ref{lem:r-pow} (with $\eta$ replaced by $\eta/2$) trivially satisfies
\[
F_{\eta}(x,y) \ll \(\frac{\Psi(x,y)}{x^{\eta \alpha/32}}\)^3 \le  \Psi(x,y)^3 \frac{1}{x^{\eta \alpha/11}} .
\]
In view of~\eqref{eq: alphaxy}, we have
 \begin{align*}
  \Psi(x,y)^3 \frac{1}{x^{\eta \alpha/11}}& \leq \Psi(x,y)^3 x^{-(\eta/11)(1+o(1))\frac{\log(1+y/\log x)}{\log y}}\\
& \leq \Psi(x,y)^3 e^{-(\eta/12)\log(1+c) \frac{\log x}{\log y}}\\
& \leq \Psi(x,y)^3 e^{-(\eta/12)\log(1+c) \frac{\log x}{K\log\log x}},
\end{align*}
 say, which is acceptable.

It remains to bound the number of solutions where at least one entry $n_i$ satisfies~\eqref{eq: sum-nu} (with $\eta$ replaced by $\eta/2$). By symmetry, we may assume without loss of generality that $n_4$ satisfies this, namely that
\[ \sum_{p:~0 < \nu_p(n_4) \le  k } \nu_p(n_4)  \log p \geq  (1-0.5\eta) \log x . 
\]
  
 \subsection{Estimating the number of atypical solutions}
  
Next we estimate the number $G_\eta(x,y)$ of solutions  
  $\(n_1,n_2,n_3,n_4\)$ to the equation 
   \begin{equation}
\label{eq: Energy Eq}
n_1+n_2 = n_3+n_4, \qquad   \(n_1,n_2,n_3,n_4\)\in \cS(x,y)^4, 
 \end{equation} 
which are atypical in the sense that 
 \[
 \gcd(n_1,n_2,n_3, n_4)  \ge x^{1-\eta}. 
 \]
 
 Clearly
   \begin{equation}
\label{eq: Bad Sols}
\begin{split}
G_\eta(x,y) & \le \sum_{\substack{d \in \cS(x,y)\\d \ge  x^{1-\eta}}} 
  \Psi(x/d,y)^3\\
  & \le  \Psi(x^\eta,y)^3  \sum_{\substack{d \in \cS(x,y)\\d \ge  x^{1-\eta}}} 1
  \le  \Psi(x^\eta,y)^3  \Psi(x,y).
  \end{split}
 \end{equation} 
 
We  show that for any (small) $\varepsilon > 0$, we can choose a sufficiently small $\eta$, 
depending only on $c$ and  $\varepsilon$ such that 
   \begin{equation}
\label{eq: Psi Psi}
   \Psi(x^\eta,y) \le  \Psi(x,y)^{(1+o(1))\varepsilon} .
 \end{equation}
Similar to Lemma~\ref{lem:r-pow}, this is another statement that may seem obvious at first sight, but is {\em not} true when $y=o(\log x)$ (as may be deduced fairly readily from Lemma~\ref{lem:de Bruijn}).
 
 We see from Lemma~\ref{lem:de Bruijn} that under the condition~\eqref{eq: small y} we have
 \[
\log  \Psi(x,y) = (1+o(1)) Z\mand 
 \log  \Psi(x^\eta,y) = (1+o(1)) Z _\eta
 \]
 as $x\to \infty$, 
 where $Z$ is as in Lemma~\ref{lem:de Bruijn}  and 
 \[
 Z_\eta = \eta \log\(1+ \eta^{-1} \frac{y}{\log x}\) \cdot \frac{\log x}{\log y}+ 
 \log\(1+ \eta \frac{\log x}{y}\)\cdot \frac{y}{\log y}.
 \]
 Hence, to establish~\eqref{eq: Psi Psi},  it is enough to show that 
    \begin{equation}
\label{eq: T1}
 \eta \log\(1+ \eta^{-1} \frac{y}{\log x}\)  \le  \varepsilon \log\(1+   \frac{y}{\log x}\)  
 \end{equation} 
 and
     \begin{equation}
\label{eq: T2}
 \log\(1+ \eta \frac{\log x}{y}\) \le  \varepsilon \log\(1+ \frac{\log x}{y}\). 
  \end{equation} 

To establish~\eqref{eq: T1} we write $ \eta  = \varepsilon/A$, with some $A\ge 1$ to be determined. 
 Hence~\eqref{eq: T1} becomes  equivalent to
     \begin{equation}
\label{eq: T1-A}
 \(1+ \varepsilon^{-1} A \frac{y}{\log x}\)  \le \(1+ \frac{y} {\log x}\)^A .
  \end{equation} 
Taking 
 \[
  A = \rf{2 (c\varepsilon)^{-1} + 1} ,
 \] 
 say, we see that~\eqref{eq: T1-A}  holds 
 since from the binomial expansion we have
 \begin{align*}
 \(1+\frac{y}{\log x}\)^A & \ge 1+ \frac{A(A-1)}{2} \(\frac{y}{\log x}\)^2\\
 & \ge 1+ \frac{A(A-1)c}{2} \frac{y}{\log x}  \ge 1 + \varepsilon^{-1} A \frac{y}{\log x}.
 \end{align*}

To establish~\eqref{eq: T2} (with the same choice of $\eta$ as above), note that we always have $\log\(1+ \eta \frac{\log x}{y}\) \leq \eta \frac{\log x}{y}$, so it  suffices to check that
\[ \frac{\log x}{y} \leq A \log\(1+ \frac{\log x}{y}\) . 
\]
But if $\frac{\log x}{y} \leq 1/2$, say, this obviously holds by the Taylor expansion of the logarithm and the fact that $A \geq 2$. And otherwise, by~\eqref{eq: small y} we  have 
\[
1/2 < \frac{\log x}{y} \leq 1/c,
\] 
and it suffices to note that 
\[
A \geq \frac{2}{c\epsilon} \geq \frac{1}{c\log(3/2)}.
\] 
This concludes the proof of~\eqref{eq: Psi Psi}.

 In particular,  for a sufficiently small $\eta> 0$ (depending on $c$) we have 
 \[
   \Psi(x^\eta,y)^3  \ll    \Psi(x,y),   
 \]
 which, after substitution in~\eqref{eq: Bad Sols}, implies 
\[
G_\eta(x,y) \ll   \Psi(x,y)^2.
\]
This too is more than acceptable.

 \subsection{Estimating the number of typical solutions}
It remains to estimate the number $E_\eta(x,y)$ of other solutions to the 
equation~\eqref{eq: Energy Eq}, that is, solutions with 
   \begin{equation}
\label{eq: Small gcd}
  \gcd\(n_1,n_2,n_3\) =  \gcd\(n_1,n_2,n_3, n_4\)  <x^{1-\eta} ,
 \end{equation} 
and for which 
 \begin{equation}
\label{eq: good n_4}
\sum_{\substack{p : \\ \nu_p(n_4) \le  k}}  \nu_p(n_4)  \log p  \geq  (1-0.5 \eta) \log x .
\end{equation}
{\em Crucially, since $n_4 \in \cS(x,y)$ we may further restrict this summation to primes $p \leq y$, without changing the assumed lower bound.} Furthermore,  we rewrite~\eqref{eq: Small gcd} as 
 \begin{equation}
\label{eq: small k-full part}
\sum_{p \le  y} \nu_p\( \gcd\(n_1,n_2,n_3\)\) \log p \le (1-\eta) \log x. 
\end{equation}

 We now (with $n_4 = n_1 + n_2 - n_3$) consider the sum
 \[
  U\(n_1, n_2, n_3\) = \sum_{\substack{p \le y\\ 
  \nu_p\( \gcd\(n_1,n_2,n_3\)\)<\nu_p(n_4) \le  k}}   \nu_p\(n_4\) \log p , 
\]
for which we write
\[
 U\(n_1, n_2, n_3\)   =    \sum_{\substack{p \le y
  \\ \nu_p(n_4) \le  k}}  \nu_p\(n_4\) \log p  - 
  \sum_{\substack{p \le y
  \\\nu_p(n_4) \le  k\\ \nu_p\( \gcd\(n_1,n_2,n_3\)\)\ge  \nu_p\(n_4\)  }}   \nu_p\(n_4 \) \log p .
\]
Next, we observe that 
 \begin{align*}
  \sum_{\substack{p \le y
  \\\nu_p(n_4) \le  k\\ \nu_p(n_4) \le  \nu_p\( \gcd\(n_1,n_2,n_3\)\)   }}   \nu_p\(n_4 \) \log p 
& \le   \sum_{\substack{p \le y
  \\\nu_p(n_4) \le  \nu_p\( \gcd\(n_1,n_2,n_3\)\)}}   \nu_p\(n_4 \) \log p \\
& \le   \sum_{ p \le y}   \nu_p\( \gcd\(n_1,n_2,n_3\)\) \log p. 
 \end{align*}
  Hence, combining~\eqref{eq: good n_4} and~\eqref{eq: small k-full part},  we derive 
  \begin{equation}
\label{eq:  U large}
 U\(n_1, n_2, n_3\)  \geq \((1-0.5 \eta) - (1-\eta)\)\log x \ge 0.5 \eta  \log x  .
 \end{equation}

In turn, the bound~\eqref{eq:  U large} implies that for 
\[
V\(n_1, n_2, n_3\) = \sum_{\substack{p \le y
  \\ \nu_p\( \gcd\(n_1,n_2,n_3\)\)< \nu_p(n_4) \le k}} \log p  
\]
we have
  \begin{equation}
\label{eq:  V large }
V\(n_1, n_2, n_3\)  \ge \frac{1}{k}  U\(n_1, n_2, n_3\)  \ge  \zeta \log x 
 \end{equation}
where $\zeta = 0.5 \eta/k$ (which, for our given values of $c$, $\eta = \eta(c)$ and $k=k(c,\eta/2)$, is just some positive constant).
 
 We now take some $\ell \in \N$.
 
For an upper bound, summing over all triples $(n_1,n_2,n_3) \in \cS(x,y)^{3}$, no longer necessarily solutions to~\eqref{eq: Energy Eq} but satisfying~\eqref{eq:  V large },  we see that
 \begin{equation}
\label{eq:  E and W}
E_\eta(x,y)  \le   \(\frac{1}{\zeta \log x}\)^\ell W
\end{equation}
where 
 \begin{align*}
W & = 
  \sum_{n_1, n_2, n_3 \in \cS(x,y)}  V\(n_1, n_2, n_3\)^\ell\\
  & \le   \sum_{n_1, n_2, n_3 \in \cS(x,y)} \(V_1\(n_1, n_2, n_3\) +V_2\(n_1, n_2, n_3\) + V_3\(n_1, n_2, n_3\)\)^\ell
 \end{align*}
with 
 \[
 V_i\(n_1, n_2, n_3\) := 
 \sum_{\substack{p \le y
 \\\nu_p\(n_i\) <  \nu_p(n_1 + n_2 - n_3) \le k}}   \log p,   \qquad i =1,2,3.
 \]
The condition that $\nu_p(n_1 + n_2 - n_3) \le k$ has now served its purpose (namely the derivation of~\eqref{eq:  V large }), and is discarded in what follows.
 
Proceeding a bit crudely to simplify matters, we get
\[
W \le  3^l \sum_{n_1, n_2, n_3 \in \cS(x,y)} \sum_{\nu=1}^3 V_\nu\(n_1, n_2, n_3\)^\ell . 
\]
By symmetry, the sums of $V_1\(n_1, n_2, n_3\)^\ell$ and $V_2\(n_1, n_2, n_3\)^\ell$ are exactly the same. The treatment of $V_1\(n_1, n_2, n_3\)$  and $V_3\(n_1, n_2, n_3\)$  are essentially identical as well, so for simplicity we only estimate $V_3\(n_1, n_2, n_3\)$ 
 (where $\nu_p\(n_3\) < \nu_p(n_1 + n_2 - n_3)$).

Expanding the $\ell$-th power into a sum over tuples of primes, and splitting up according to the number $r$ of distinct primes in each tuple, we find
\begin{align*}
\sum_{n_1, n_2, n_3 \in \cS(x,y)} V_3\(n_1, n_2, n_3\)^{\ell}&\\
 \leq  \sum_{r=1}^{\ell}  r^\ell  \( \log y\)^{\ell-r} &
\sum_{p_1 <  \ldots < p_r  \leq y}  \prod_{j=1}^r \log p_j\\
& \qquad \sum_{\substack{n_1, n_2, n_3 \in\cS(x,y) \\  \nu_{p_j}\(n_3\)  < \nu_{p_j} (n_1 + n_2 - n_3)    \\ \forall \, j =1, \ldots, r}}1 .
 \end{align*}
 
 Clearly, the inequality  $\nu_{p_j} (n_1 + n_2 - n_3)   >\nu_{p_j}\(n_3\) $ implies in particular that 
  $\nu_{p_j} (n_1 + n_2)  = \nu_{p_j}\(n_3\)$. 
  Hence, fixing  $n_1, n_2 \in \cS(x,y)$ and denoting $\nu_j =  \nu_{p_j} (n_1 + n_2)$ we see that $n_3$ must be of the form
\[
n_3  = p_1^{\nu_1} \ldots p_r^{\nu_r} \widetilde n_3
\]
where $\widetilde n_3$  lies in a given {\em coprime} residue class (depending on $n_1, n_2$) modulo $p_1 \ldots p_r$. Recall that $\Psi(x,y; q, a)$ denotes the number of $y$-smooth integers $n \le x$ with 
$n \equiv a \pmod q$. It is also convenient to set 
\[
\Psi^*(x,y; q) := \max_{a\in \Z:~\gcd(a,q)=1} \Psi(x,y; q, a)
\]
We summarise the above discussion as the bound
 \begin{align*}
W
 \leq 3 \Psi(x,y)^2  \sum_{r=1}^{\ell}  
  (3r)^\ell &
  \( \log y\)^{\ell-r} \\
 &  \sum_{p_1 <  \ldots < p_r  \leq y}  \Psi^*(x,y; p_1\ldots p_r) \prod_{j=1}^r \log p_j .
\end{align*}

Observe  that for $q = p_1\ldots p_r$ we have 
 \begin{align*}
 (2\log q)^{(\log q)/\log y} & = q^{\log(2\log q)/\log y} \\
 &= (p_1\ldots p_r)^{\log(2\log q)/\log y} \leq (p_1\ldots p_r)^{\log(2r\log y)/\log y}.
  \end{align*}

Invoking the second part of Lemma~\ref{lem:smoothapbound} (which is certainly valid provided $y^{\ell} \leq x$ and $\ell \leq 0.49y/\log y$) to upper bound $\Psi^*(x,y; p_1\ldots p_r)$,
we obtain
 \begin{align*}
W& \ll y (y + (\ell \log y)^2) \Psi(x,y)^3\\
& \qquad \qquad \qquad   \times \sum_{r=1}^{\ell}     (3r)^\ell
  \( \log y\)^{\ell-r}  \sum_{p_1 <  \ldots < p_r  \leq y} 
  \prod_{j=1}^r \frac{\log p_j}{p_j^{1- \log(2r\log y)/\log y}} \\
  & \ll y (y + (\ell \log y)^2) \Psi(x,y)^3 \\
& \qquad \qquad \qquad   \times\sum_{r=1}^{\ell} (3r)^\ell \( \log y\)^{\ell-r}
  \frac{1}{r!} \(\sum_{p  \leq y} \frac{\log p}{p^{1- \log(2r\log y)/\log y}}\)^r .
 \end{align*}

The Prime Number Theorem implies 
\[
\sum_{p  \leq y} \frac{\log p}{p^{1- \log(2r\log y)/\log y}} \ll \frac{y^{\log(2r\log y)/\log y}}{(\log(2r\log y)/\log y)} \ll \frac{r (\log y)^2}{\log(2r\log y)}.
\]
Hence, using the elementary inequality  $1/r! \leq (e/r)^r$, 
we finally deduce
\begin{align*}
W & \ll  y (y + (\ell \log y)^2) \Psi(x,y)^3 \( \log y\)^{\ell}  \sum_{r=1}^{\ell} (3r)^\ell \left(\frac{B\log y}{\log(2r\log y)} \right)^r \nonumber \\
& \ll  y (y + (\ell \log y)^2) \Psi(x,y)^3 \left(\frac{3B\ell (\log y)^2}{\log(2\ell)} \right)^{\ell} \nonumber
\end{align*}
for a suitable absolute constant $B$. (Here, the last inequality may be deduced by splitting the sum according to whether $r \leq \ell/\log y$ or $r > \ell/\log y$, say.)

Now invoking~\eqref{eq:  E and W}, we get
\[ E_\eta(x,y) \ll y (y + (\ell \log y)^2) \Psi(x,y)^3 \left(\frac{3B\ell (\log y)^2}{\zeta \log x \log(2\ell)} \right)^{\ell} . 
\]
Choosing 
\[
\ell = \min\left\{ \fl{\frac{\zeta \log x (\log\log x)}{4B(\log y)^2}}, \fl{ \frac{\log x}{\log y}}r,\fl{\frac{0.49y}{\log y} } \right\},
\]
say, satisfies the restrictions $y^{\ell} \leq x$ and $\ell \leq 0.49y/\log y$, and yields the bound claimed in Theorem~\ref{thm:energy-2}.

 \section*{Acknowledgements}
 
We would like to thank P\"ar Kurlberg for valuable discussions on this problem.

This research was partially supported by the Swedish Research Council [grant no. 2021-06594], while all of the authors were in residence at Institut Mittag-Leffler, Djursholm, Sweden, during the 2024 Analytic Number Theory program.

Some of the research and writing up was done with support from the Simons Foundation and the Centre de Recherches Math\'ematiques (CRM), Montr\'eal, while A.J.H. was in residence as Aisenstadt Chair during the 2026 Universal Statistics in Number Theory thematic semester.  
L.M. was partially supported by Swedish Research Council (VR) grant 2021-04526 and thanks CRM for support during a shorter stay at the 2026 thematic semester.
During the preparation of this work I.E.S. was also supported by the Australian Research Council Grant DP230100534, he would also like to thank the Max Planck Institute for Mathematics, Bonn, for its stimulating environment and hospitality. 

For the purpose of open access, the authors have applied a Creative Commons Attribution (CC-BY) licence to any Author Accepted Manuscript version arising from this submission.

No AI tools were used in the research or writing of this paper.

\end{document}